\documentclass[twoside,11pt]{article}

\usepackage{amsmath}
\usepackage{amssymb}
\usepackage{amsthm}
\usepackage{amsfonts}
\usepackage{fancyhdr}
\usepackage{indentfirst}
\usepackage{appendix}
\usepackage{graphicx}
\usepackage{setspace}
\usepackage{cite}
\usepackage{xcolor}
\usepackage{titlesec}
\usepackage{geometry}

\usepackage{hyperref}
\hypersetup{bookmarksnumbered=true,colorlinks=true,
linkcolor=blue,citecolor=blue,urlcolor=blue}

\makeatletter
\renewcommand\Hy@numberline[1]{#1. }
\makeatother

\titleformat{\section}[hang]
{\large\bfseries}{\thesection.}{0.48em}{}
\titleformat{\subsection}[runin]
{\normalsize\bfseries}{\thesubsection.}{0.48em}{}[.\MC]

\newtheorem{lemma}{Lemma}[section]
\newtheorem{proposition}{Proposition}[section]
\newtheorem{theorem}{Theorem}[section]

\theoremstyle{definition}

\newtheorem{remark}{Remark}[section]

\numberwithin{equation}{section}
\allowdisplaybreaks[4]
\date{}

\def \uh {u_h}
\def \uz {u_3}
\def \bh {b_h}
\def \bz {b_3}
\def \vh {v_h}

\def \mh {m_h}

\def \ta {\theta}

\def \uhe {u^\e_h}
\def \uze {u^\e_3}
\def \bhe {b^\e_h}
\def \bze {b^\e_3}
\def \tae {\theta^\e}
\def \pe {p^\e}

\def \uf {u_\text{I}}
\def \bf {b_\text{I}}
\def \tf {\theta_\text{I}}
\def \pf {p^\text{I}_\nu}
\def \ug {u_\text{II}}
\def \bg {b_\text{II}}
\def \tg {\theta_\text{II}}
\def \pg {p^\text{II}_\nu}

\def \Uh {U_h}
\def \Bh {B_h}
\def \Th {\vartheta}
\def \Pn {P_\nu}
\def \uc {u^{in}_\text{I}}
\def \bc {b^{in}_\text{I}}
\def \tc {\theta^{in}_\text{I}}
\def \ud {u^{in}_\text{II}}
\def \bd {b^{in}_\text{II}}
\def \td {\theta^{in}_\text{II}}

\def \O {\varOmega}
\def \e {\varepsilon}

\def \d {\cdot}
\def \p {\partial}
\def \pt {\partial_t}
\def \pz {\partial_z}
\def \pzz {\partial^2_z}
\def \n {\nabla}
\def \nh {\nabla_h}
\def \la {\Delta}
\def \lah {\Delta_h}

\newcommand{\wi}{\widetilde}
\newcommand{\ov}{\overline}

\newcommand{\MC}{\!}

\newcommand{\ie}{i.e.}
\newcommand{\eg}{e.g.}
\newcommand{\ea}{\textit{et al.}}
\newcommand{\rf}[1]{\eqref{#1}}

\newcommand{\norm}[1]{\left\lVert#1\right\rVert}
\newcommand{\abs}[1]{\left|#1\right|}
\newcommand{\xkh}[1]{\left(#1\right)}
\newcommand{\zkh}[1]{\left[#1\right]}
\newcommand{\dkh}[1]{\left\{#1\right\}}

\newcommand{\ds}[1]{\int^t_0#1ds}

\newcommand{\dz}[1]{\int^0_{-l}#1dz}
\newcommand{\dx}[1]{\int^z_{-l}#1d\xi}

\newcommand{\mm}[1]{\int_{G}#1dG}
\newcommand{\oo}[1]{\int_{\O}#1d\O}

\begin{document}

\title{Global well-posedness of strong solutions to the hydrostatic MHD-Boussinesq equations
\footnotetext{$^*$Corresponding author.}
\footnotetext{\hspace{4pt}\textit{E-mail addresses}:
\href{mailto:wywlzhou@163.com}{wywlzhou@163.com}(W. Zhou), 
\href{mailto:zhengmaochen@aliyun.com}{zhengmaochen@aliyun.com}(Z. Chen),\\
\href{mailto:rongrongstudy@163.com}{rongrongstudy@163.com}(R. Rong)}}

\author{Wenli Zhou$^{1,2,*}$, Zhengmao Chen$^1$, Rong Rong$^{3}$\\[1.26ex]
\textit{\normalsize $^1$School of Mathematics and Statistics, Guangxi Normal University,}\\[0.32ex]
\textit{\normalsize Guilin 541006, PR China}\\[0.32ex]
\textit{\normalsize $^2$School of Mathematics and Statistics, Shanxi University,}\\[0.32ex]
\textit{\normalsize Taiyuan 030006, PR China}\\[0.32ex]
\textit{\normalsize $^3$School of Mathematics and Statistics, Xiamen University of Technology,}\\[0.32ex]
\textit{\normalsize Xiamen 361024, PR China}}

\maketitle\thispagestyle{empty}\vspace{-8mm}

\begin{quote}\small
\textbf{Abstract} The hydrostatic MHD-Boussinesq equations are formally obtained by replacing the vertical momentum equation of the MHD-Boussinesq equations with the hydrostatic approximation.~This paper is concerned with the initial-boundary value problem of the hydrostatic MHD-Boussinesq equations in the 3-D case.~More precisely, we prove the global existence and uniqueness of strong solutions to the hydrostatic MHD-Boussinesq equations for large initial data. 


\end{quote}

\section{Introduction}\label{se:1}
The MHD-Boussinesq system models the convection of an incompressible flow driven by the buoyant effect of a thermal or density field, and the Lorenz force, generated by the magnetic field of the fluid\cite{la2017}. For the MHD-Boussinesq equations, the Cauchy problem and the initial-boundary value problem were first studied in the 2-D case in the work of \cite{GG2016,bd2016,lj2017}, and the corresponding well-posedness results were established. Considering the 3-D case, Larios and Pei \cite{la2017} obtained a regularity criterion for MHD-Boussinesq system without thermal diffusion. Liu \ea \cite{lh2019} proved the global well-posedness of the MHD-Boussinesq system with a nonlinear damping term for large initial data in the 3-D case.~The global regularity of large axisymmetric solutions without swirl component was established by Bian and Pu \cite{px2020} in the absence of magnetic diffusion and heat convection.~Subsequently, Guo \ea \cite{gz2023} proved the global existence of axisymmetric strong solutions with swirl component of velocity and investigated the long-time behaviors of these solutions. Li \ea \cite{lx2022} studied the global existence and decay estimates of solutions for the MHD-Boussinesq system with stratification effects. For the MHD-Boussinesq system with only vertical dissipation in the domain $\mathbb{T} \times \mathbb{R}$, the nonlinear stability around the Couette flow was established by Bian \ea \cite{mj2021}. Moreover, Niu \ea \cite{nd2024} investigated the nonlinear stability of 2D MHD-Boussinesq equations near the hydrostatic equilibrium. One may also refer to other work \cite{lz2025,px2026,yx2026} for the stability analysis of the hydrostatic equilibrium.

Based on the large-scale analysis of fluid motion, the primitive equations can be derived by taking the aspect ratio limit of the hydrodynamic equations(see, \eg, \cite{lt2019,yu2022,xp2023,wz2025,gn2022}). That is to say, the primitive equations of the MHD-Boussinesq equations are formally obtained by replacing the vertical momentum equation of the MHD-Boussinesq equations with the hydrostatic approximation. Therefore, we refer to this model as the hydrostatic MHD-Boussinesq equations(HMHDB). The systematically mathematical analysis of the primitive equations was initialed by Lions \ea \cite{jl1992,rt1992} in the 1990s, and the authors proved the global existence of weak solutions. Compared with the three-dimensional Navier-Stokes equations, a significant breakthrough is that the global existence of strong solutions to the primitive equations was established by Cao and Titi \cite{ct2007} in the three-dimensional case. The existence of global strong solutions to the primitive equations was also proved later by Kukavica and Ziane \cite{mz2007} in the case of mixed Dirichlet and Neumann boundary conditions, see also \cite{mh2016,ym2020} for the $L^p$ settings. Guo and Huang\cite{hd2009} obtained the existence and uniqueness of global strong solutions to the stochastic primitive equations. The investigation on the global regularity of the primitive equations with partial dissipation can be found in the work of \cite{li2022,cc2017,es2020,es2016}. The global well-posedness and the large time behavior of the free boundary value problem for the primitive equations with heat insulation was studied by Guo \ea\cite{bd2023}. For the primitive equations of the MHD equations, namely the hydrostatic MHD equations, Du and Li \cite{dl2024} proved the global existence and uniqueness of strong solutions in the 3-D case. 

In this paper, we study the global well-posedness of strong solutions for the hydrostatic MHD-Boussinesq equations with mixed boundary conditions. Let $\O=G\times(-l,0)$ be a cylindrical domain, where $G$ is a smooth bounded domain in $\mathbb{R}^2$. The hydrostatic MHD-Boussinesq equations defined in $\O$ read as
\begin{equation} \label{eq:hmhdb}
\begin{cases}
  \pt\uh-\la\uh+(\uh\d\nh)\uh+\uz\pz\uh-(\bh\d\nh)\bh-\bz\pz\bh+\nh p=0,\\
  \pt\bh-\la\bh+(\uh\d\nh)\bh+\uz\pz\bh-(\bh\d\nh)\uh-\bz\pz\uh=0,\\
  \pz p-\ta=0,\\
  \pt\ta-\la\ta+\uh\d\nh\ta+\uz\pz\ta=0,\\
  \nh\d\uh+\pz\uz=\nh\d\bh+\pz\bz=0,
\end{cases}
\end{equation}where the velocity field $u=(\uh,\uz)$ with $\uh=(u_1,u_2)$, the magnetic field $b=(\bh,\bz)$ with $\bh=(b_1,b_2)$, the pressure $p$ and the temperature $\ta$ are the unknowns. Denote by $\nh=(\p_x,\p_y)$ the horizontal gradient operator. Then the horizontal Laplacian operator $\lah$ is given by
\begin{equation*}
  \lah=\nh\d\nh=\p^2_{x}+\p^2_{y}.
\end{equation*}

We supply system \rf{eq:hmhdb} with the initial condition 
\begin{equation}
  (\uh,\bh,\ta)|_{t=0}=(\uh^{in},\bh^{in},\ta^{in}). \label{eq:ubt}
\end{equation}
The boundary of $\O$ consists of the surface $\Gamma_u$, the bottom $\Gamma_b$, and the side $\Gamma_s$:
\begin{equation*}
  \Gamma_u=G \times \dkh{0}, \quad \Gamma_b=G \times \dkh{-l}, \quad \Gamma_s=\p G\times(-l,0).
\end{equation*}Then we equip system \rf{eq:hmhdb} with the following boundary conditions:
\begin{gather}
  (\pz\uh,\pz\bh,\pz\ta)|_{\Gamma_u}=0, (\uz,\bz)|_{\Gamma_u}=0, \label{ga:mau}\\
  (\pz\uh,\pz\bh,\pz\ta)|_{\Gamma_b}=0, (\uz,\bz)|_{\Gamma_b}=0, \label{ga:mab}\\
  (\uh,\bh)|_{\Gamma_s}=0, (\p_n \ta+\sigma\ta)|_{\Gamma_s}=0, \label{ga:mas}
\end{gather}where $\sigma$ is a nonnegative constant.

Throughout this paper, we will use the same notation $L^p(\O)$ or $H^m(\O)$ to denote both a space itself and its finite product spaces. For simplicity, we denote by notations $\norm{\d}_p$ and $\norm{\d}_{p,G}$ the $L^p(\O)$ norm and the $L^p(G)$ norm, respectively. The main result of this paper is as follows.

\begin{theorem}\label{th:ubt}
Suppose that $(\uh^{in},\bh^{in},\ta^{in}) \in H^1(\O)$ with $\dz{\nh\d\uh^{in}}=\dz{\nh\d\bh^{in}}=0$. Then, for any $T>0$, there exists a unique strong solution $(\uh,\bh,\ta)$ depending continuously on the initial data to system \rf{eq:hmhdb} on the time interval $[0,T]$, subject to the initial and boundary conditions \rf{eq:ubt}--\rf{ga:mas}, such that
\begin{gather*}
  (\uh,\bh,\ta) \in C([0,T];H^1(\O)) \cap L^2(0,T;H^2(\O)),\\
  (\pt\uh,\pt\bh,\pt\ta) \in L^2(0,T;L^2(\O)).
\end{gather*}
\end{theorem}

\begin{remark}
Let $\e=H/L$ be the aspect ratio, measured the ratio of the vertical scale $H$ to the horizontal scale $L$ of the fluid. Consider the anisotropic MHD-Boussinesq defined in $\O_\e=G\times(-l\e,0)$, where the velocity field $u=(\uh,\uz)$, the magnetic field $b=(\bh,\bz)$, the pressure $p$ and the temperature $\ta$ are the unknowns. We introduce some scaling transformations
\begin{gather*}
  (\uh,\uz)=\xkh{\uhe(x,y,z/\e,t),\e\uze(x,y,z/\e,t)},\\
  (\bh,\bz)=\xkh{\bhe(x,y,z/\e,t),\e\bze(x,y,z/\e,t)},\\
  \ta(x,y,z,t)=(1/\e)\tae(x,y,z/\e,t), \\ p(x,y,z,t)=\pe(x,y,z/\e,t)
\end{gather*}for any $(x,y,z)\in\O$. Assume that $\mu_1=\mu_2=\mu_3=O(1)$,~$\nu_1=\nu_2=\nu_3=O(\e^2)$. Here, $\mu_i$ and $\nu_i$ represents the horizontal and vetical dissipation coefficients respectively. Under these scalings, the anisotropic MHD-Boussinesq defined on $\O_\e$ becomes the scaled MHD-Boussinesq equations defined on $\O$. When $\e$ goes to zero, the scaled MHD-Boussinesq equations formally converges to the hydrostatic MHD-Boussinesq equations \rf{eq:hmhdb}.
\end{remark}

\begin{remark}
The global existence and uniqueness of strong solutions to the primitive equations with the slip
boundary conditions on the side $\Gamma_s$ are obtained by Cao and Titi \cite{ct2007} for large initial data in the 3-D case. In the presence of a magnetic field, Theorem \ref{th:ubt} establishes the global well-posedness of the hydrostatic MHD-Boussinesq equations with the non-slip boundary conditions for $\uh$ and $\bh$ on $\Gamma_s$. We point out that Theorem \ref{th:ubt} still holds when $\uh$ and $\bh$ satisfy the slip boundary conditions on $\Gamma_s$.
\end{remark}

\begin{remark}
For the hydrostatic MHD equations with the periodic boundary conditions, Du and Li \cite{dl2024} proved the global existence and uniqueness of strong solutions in the 3-D case, where the initial conditions have integral average zero. Under the periodic boundary conditions, the conclusion of Theorem \ref{th:ubt} remains valid when the zero-average conditions are not imposed on the initial data.
\end{remark}

The rest of this paper is organized as follows. Section \ref{se:2} presents a crucial lemma that will be used in subsequent sections and reformulates the hydrostatic MHD-Boussinesq equations. The a priori estimates on the hydrostatic MHD-Boussinesq equations are obtained in Section \ref{se:3}, while the proof of Theorem \ref{th:ubt} is given in Section \ref{se:4}.

\section{Preliminaries}\label{se:2}
In this section, we first present a crucial lemma (see \cite{cc2017}), which will be frequently used throughout the paper.
\begin{lemma} \label{le:f123}
Let $R$ be the diameter of the region G. Then the following inequalities hold
\begin{flalign*}
  \mm{&\xkh{\dz{f_1(x,y,z)}} \xkh{\dz{f_2(x,y,z)f_3(x,y,z)}}}\\
  &\leq C\norm{f_1}^{1/2}_2 \xkh{\frac{\norm{f_1}^{1/2}_2}{\sqrt{R}}+\norm{\nh f_1}^{1/2}_2}
  \norm{f_2}^{1/2}_2 \xkh{\frac{\norm{f_2}^{1/2}_2}{\sqrt{R}}+\norm{\nh f_2}^{1/2}_2} \norm{f_3}_2
\end{flalign*}and
\begin{flalign*}
  \mm{&\xkh{\dz{f_1(x,y,z)}} \xkh{\dz{f_2(x,y,z)f_3(x,y,z)}}}\\
  &\leq C\norm{f_2}^{1/2}_2 \xkh{\frac{\norm{f_2}^{1/2}_2}{\sqrt{R}}+\norm{\nh f_2}^{1/2}_2}
  \norm{f_3}^{1/2}_2 \xkh{\frac{\norm{f_3}^{1/2}_2}{\sqrt{R}}+\norm{\nh f_3}^{1/2}_2} \norm{f_1}_2
\end{flalign*}for every~$f_1,f_2,f_3$~such that the quantities on the right-hand side are finite,~where~$C$~is a positive constant.
\end{lemma}

In order to obtain the a priori estimates on the hydrostatic MHD-Boussinesq equations, we will use the given conditions and appropriately introduce some variables to reformulate system \rf{eq:hmhdb}. From the incompressible conditions and the given boundary conditions, we get
\begin{gather*}
  \uz(x,y,z,t)=-\dx{\nh\d\uh(x,y,\xi,t)},\\
  \bz(x,y,z,t)=-\dx{\nh\d\bh(x,y,\xi,t)}.
\end{gather*}In particular, we have
\begin{equation*}
  \dz{\nh\d\uh(x,y,z,t)}=\dz{\nh\d\bh(x,y,z,t)}=0.
\end{equation*}Integrating the third equation of system \rf{eq:hmhdb} with respect to $z$ yields
\begin{equation*}
  p(x,y,z,t)=p_\nu(x,y,t)+\dx{\ta(x,y,\xi,t)},
\end{equation*}where $p_\nu(x,y,t)$ represents unknown surface pressure as $z=-l$. Based on the above relations, we can rewrite system \rf{eq:hmhdb} as
\begin{flalign}
  &\pt\uh-\la\uh+(\uh\d\nh)\uh-\xkh{\dx{\nh\d\uh}}\pz\uh+\nh p_\nu\nonumber\\
  &-(\bh\d\nh)\bh+\xkh{\dx{\nh\d\bh}}\pz\bh+\dx{\nh\ta}=0, \label{fl:uhr}\\
  &\pt\bh-\la\bh+(\uh\d\nh)\bh-\xkh{\dx{\nh\d\uh}}\pz\bh\nonumber\\
  &-(\bh\d\nh)\uh+\xkh{\dx{\nh\d\bh}}\pz\uh=0, \label{fl:bhr}\\
  &\pt\ta-\la\ta+\uh\d\nh\ta-\xkh{\dx{\nh\d\uh}}\pz\ta=0, \label{fl:tar} 
\end{flalign}subject to the initial and boundary conditions
\begin{gather}
  (\uh,\bh,\ta)|_{t=0}=(\uh^{in},\bh^{in},\ta^{in}), \label{eq:ubtr}\\
  (\pz\uh,\pz\bh,\pz\ta)|_{{\Gamma_u}\cup{\Gamma_b}}=0, \label{ga:maur}\\
  (\uh,\bh)|_{\Gamma_s}=0, (\p_n \ta+\sigma\ta)|_{\Gamma_s}=0. \label{ga:masr}
\end{gather}We introduce the Elsässer variables
\begin{equation*}
  \vh=\uh+\bh, \mh=\uh-\bh.
\end{equation*}Then system \rf{fl:uhr}--\rf{fl:tar} with \rf{eq:ubtr}--\rf{ga:masr} can be reformulated as
\begin{flalign}
  &\pt\vh-\la\vh+(\mh\d\nh)\vh-\xkh{\dx{\nh\d\mh}}\pz\vh+\nh p_\nu+\dx{\nh\ta}=0, \label{fl:uhe}\\
  &\pt\mh-\la\mh+(\vh\d\nh)\mh-\xkh{\dx{\nh\d\vh}}\pz\mh+\nh p_\nu+\dx{\nh\ta}=0, \label{fl:bhe}\\
  &\pt\ta-\la\ta+\frac{1}{2}(\vh+\mh)\d\nh\ta-\frac{1}{2}\xkh{\dx{\nh\d(\vh+\mh)}}\pz\ta=0, \label{fl:tae} 
\end{flalign}corresponding to the initial and boundary conditions
\begin{gather}
  (\vh,\mh,\ta)|_{t=0}=(\vh^{in},\mh^{in},\ta^{in}), \label{eq:btre}\\
  (\pz\vh,\pz\mh,\pz\ta)|_{{\Gamma_u}\cup{\Gamma_b}}=0, \label{ga:aure}\\
  (\vh,\mh)|_{\Gamma_s}=0, (\p_n \ta+\sigma\ta)|_{\Gamma_s}=0. \label{ga:asre}
\end{gather}Let 
\begin{equation*}
  \ov{g}(x,y)=\frac{1}{l}\dz{g(x,y,z)} 
\end{equation*}represent the integral average of $g(x,y,z)$ over the interval $(-l, 0)$ with respect to $z$. Then the perturbation of $g(x,y,z)$ with respect to the barotropic mode $\ov{g}(x,y)$ is denoted as the baroclinic mode 
\begin{equation*}
  \wi{g}(x,y,z)=g(x,y,z)-\ov{g}(x,y). 
\end{equation*}Taking the integral averages of equations \rf{fl:uhe} and \rf{fl:bhe} in the vertical direction, $\ov{\vh}$ and $\ov{\mh}$ satisfy the following equations and boundary conditions:
\begin{flalign}
  &\pt\ov{\vh}-\la_h\ov{\vh}+(\ov{\mh}\d\nh)\ov{\vh}
  +\frac{1}{l}\dz{\zkh{(\wi{\mh}\d\nh)\wi{\vh}+(\nh\d\wi{\mh})\wi{\vh}}}\nonumber\\
  &+\nh p_\nu+\frac{1}{l}\dz{\xkh{\dx{\nh\ta}}}=0, \label{fl:uhr1}\\
  &\pt\ov{\mh}-\la_h\ov{\mh}+(\ov{\vh}\d\nh)\ov{\mh}
  +\frac{1}{l}\dz{\zkh{(\wi{\vh}\d\nh)\wi{\mh}+(\nh\d\wi{\vh})\wi{\mh}}}\nonumber\\
  &+\nh p_\nu+\frac{1}{l}\dz{\xkh{\dx{\nh\ta}}}=0, \label{fl:hhr1}\\
  &\nh\d\ov{\vh}=\nh\d\ov{\mh}=0, \forall(x,y) \in G, (\ov{\vh},\ov{\mh})=0, on~\p G. \label{fl:gxy1} 
\end{flalign}Consequently, $\wi{\vh}$ and $\wi{\mh}$ satisfy the following equations and boundary conditions:
\begin{flalign}
  &\pt\wi{\vh}-\la\wi{\vh}+(\wi{\mh}\d\nh)\wi{\vh}-\xkh{\dx{\nh\d\wi{\mh}}}\pz\wi{\vh}
  +(\wi{\mh}\d\nh)\ov{\vh}+(\ov{\mh}\d\nh)\wi{\vh}\nonumber\\
  &-\frac{1}{l}\dz{\zkh{(\wi{\mh}\d\nh)\wi{\vh}+(\nh\d\wi{\mh})\wi{\vh}}}
  +\dx{\nh\ta}-\frac{1}{l}\dz{\xkh{\dx{\nh\ta}}}=0, \label{fl:uhr3}\\
  &\pt\wi{\mh}-\la\wi{\mh}+(\wi{\vh}\d\nh)\wi{\mh}-\xkh{\dx{\nh\d\wi{\vh}}}\pz\wi{\mh}
  +(\wi{\vh}\d\nh)\ov{\mh}+(\ov{\vh}\d\nh)\wi{\mh}\nonumber\\
  &-\frac{1}{l}\dz{\zkh{(\wi{\vh}\d\nh)\wi{\mh}+(\nh\d\wi{\vh})\wi{\mh}}}
  +\dx{\nh\ta}-\frac{1}{l}\dz{\xkh{\dx{\nh\ta}}}=0, \label{fl:hhr3}\\
  &(\pz\wi{\vh},\pz\wi{\mh})|_{{\Gamma_u}\cup{\Gamma_b}}=0, (\wi{\vh},\wi{\mh})|_{\Gamma_s}=0. \label{fl:gxy3} 
\end{flalign}

\section{A priori estimates on HMHDB}\label{se:3}
In this section, we will establish the a priori estimates on the hydrostatic MHD-Boussinesq equations. Therefor, we first perform the basic energy estimates on system \rf{fl:uhe}--\rf{fl:tae} with \rf{eq:btre}--\rf{ga:asre}.
\begin{proposition}\label{po:r1}
Assume that $(\vh^{in},\mh^{in},\ta^{in}) \in L^2(\O)$. Then we have
\begin{equation*}
  \sup_{0 \leq s \leq t}\norm{(\vh,\mh,\ta)}^2_2(s)+\ds{\norm{\n(\vh,\mh,\ta)}^2_2} \leq r_1(t)
\end{equation*}for any $t \in [0,\infty)$, where $r_1(t)=e^{Ct}\norm{(\vh^{in},\mh^{in},\ta^{in})}^2_2.$
\end{proposition}
\begin{proof}
Multiplying \rf{fl:uhe}, \rf{fl:bhe} and \rf{fl:tae} by $\vh$, $\mh$ and $\ta$, respectively, integrating over $\O$, and integrating by parts, we deduce that
\begin{flalign*}
  &\frac{1}{2}\frac{d}{dt}\norm{(\vh,\mh,\ta)}^2_2+\norm{\n(\vh,\mh,\ta)}^2_2
  +\sigma\norm{\ta}^2_{2,\Gamma_s}\nonumber\\
  &\qquad=-\oo{\xkh{\dx{\nh\ta}}\d\vh}-\oo{\xkh{\dx{\nh\ta}}\d\mh},
\end{flalign*}where we have used the following fact that
\begin{equation*}
  \oo{\nh p_\nu\d\vh}=\oo{\nh p_\nu\d\mh}=0.
\end{equation*}By virtue of Hölder's inequality and Young's inequality, we have
\begin{equation*}
  \frac{d}{dt}\norm{(\vh,\mh,\ta)}^2_2+\norm{\n(\vh,\mh,\ta)}^2_2 \leq C\norm{(\vh,\mh,\ta)}^2_2.
\end{equation*}Applying Gronwall's inequality to the above inequality yields the estimate in the Proposition \ref{po:r1}.
\end{proof}

To obtain the $L^2$ estimate on $(\pz\vh,\pz\mh,\pz\ta)$, the most crucial step is to establish the $L^4$ estimates on the system of the baroclinic mode, \ie, system \rf{fl:uhr3}--\rf{fl:gxy3}.
\begin{proposition}\label{po:r2}
Assume that $(\vh^{in},\mh^{in}) \in H^1(\O)$. Then we have
\begin{equation*}
  \sup_{0 \leq s \leq t}\xkh{\norm{\wi{\vh}}^4_4+\norm{\wi{\mh}}^4_4}(s)
  +\ds{\oo{\xkh{|\wi{\vh}|^2|\n\wi{\vh}|^2+|\wi{\mh}|^2|\n\wi{\mh}|^2}}} \leq r_2(t)
\end{equation*}for any $t \in [0,\infty)$, where $r_2(t)=Ce^{C(1+t)r_1(t)}\zkh{\norm{\vh^{in}}^4_{H^1(\O)}+\norm{\mh^{in}}^4_{H^1(\O)}+(1+t)r_1(t)}.$
\end{proposition}
\begin{proof}
Taking the $L^2$ inner product of equations \rf{fl:uhr3} and \rf{fl:hhr3} with $|\wi{\vh}|^2\wi{\vh}$ and $|\wi{\mh}|^2\wi{\mh}$, respectively, then it follows from integration by parts that
\begin{flalign}
  &\frac{1}{4}\frac{d}{dt}\norm{\wi{\vh}}^4_4
  +\oo{|\wi{\vh}|^2\xkh{|\n\wi{\vh}|^2+2\abs{\n|\wi{\vh}|}^2}}\nonumber\\
  &\qquad+\frac{1}{4}\frac{d}{dt}\norm{\wi{\mh}}^4_4 
  +\oo{|\wi{\mh}|^2\xkh{|\n\wi{\mh}|^2+2\abs{\n|\wi{\mh}|}^2}}\nonumber\\
  &\quad=\oo{\zkh{-(\wi{\mh}\d\nh)\ov{\vh}\d|\wi{\vh}|^2\wi{\vh}
  -(\wi{\vh}\d\nh)\ov{\mh}\d|\wi{\mh}|^2\wi{\mh}}}\nonumber\\
  &\qquad+\oo{\dkh{\frac{1}{l}\dz{\zkh{(\wi{\mh}\d\nh)\wi{\vh}
  +(\nh\d\wi{\mh})\wi{\vh}}}}\d|\wi{\vh}|^2\wi{\vh}}\nonumber\\
  &\qquad+\oo{\dkh{\frac{1}{l}\dz{\zkh{(\wi{\vh}\d\nh)\wi{\mh}
  +(\nh\d\wi{\vh})\wi{\mh}}}}\d|\wi{\mh}|^2\wi{\mh}}\nonumber\\
  &\qquad+\oo{\zkh{\frac{1}{l}\dz{\xkh{\dx{\nh\ta}}}-\dx{\nh\ta}}
  \d\xkh{|\wi{\vh}|^2\wi{\vh}+|\wi{\mh}|^2\wi{\mh}}}\nonumber\\
  &\qquad=:I_1+I_2+I_3+I_4.\label{fl:ub4}  
\end{flalign}Owing to Hölder's inequality, we obtain
\begin{flalign}
  I_1&=\oo{\zkh{-(\wi{\mh}\d\nh)\ov{\vh}\d|\wi{\vh}|^2\wi{\vh}
  -(\wi{\vh}\d\nh)\ov{\mh}\d|\wi{\mh}|^2\wi{\mh}}}\nonumber\\
  &\leq C\oo{|\wi{\mh}||\nh\ov{\vh}||\wi{\vh}|^3}
  +C\oo{|\wi{\vh}||\nh\ov{\mh}||\wi{\mh}|^3}\nonumber\\
  &\leq C\mm{|\nh\ov{\vh}|\xkh{\dz{|\wi{\mh}||\wi{\vh}|^3}}}
  +C\mm{|\nh\ov{\mh}|\xkh{\dz{|\wi{\vh}||\wi{\mh}|^3}}}\nonumber\\
  &\leq C\mm{|\nh\ov{\vh}|\xkh{\dz{\xkh{|\wi{\vh}|^4
  +|\wi{\mh}|^4}}}^{1/2}\xkh{\dz{|\wi{\vh}|^4}}^{1/2}}\nonumber\\
  &\quad+C\mm{|\nh\ov{\mh}|\xkh{\dz{\xkh{|\wi{\vh}|^4
  +|\wi{\mh}|^4}}}^{1/2}\xkh{\dz{|\wi{\mh}|^4}}^{1/2}}.\label{fl:vbi1}
\end{flalign}Using Hölder's inequality once more, we have
\begin{flalign}
  &\mm{|\nh\ov{\vh}|\xkh{\dz{\xkh{|\wi{\vh}|^4+|\wi{\mh}|^4}}}^{1/2}
  \xkh{\dz{|\wi{\vh}|^4}}^{1/2}}\nonumber\\
  &\qquad\leq C\norm{\nh\ov{\vh}}_{2,G}\xkh{\mm{\xkh{\dz{|\wi{\mh}|^4}}^2}}^{1/4}
  \xkh{\mm{\xkh{\dz{|\wi{\vh}|^4}}^2}}^{1/4}\nonumber\\
  &\qquad\quad+C\norm{\nh\ov{\vh}}_{2,G}\xkh{\mm{\xkh{\dz{|\wi{\vh}|^4}}^2}}^{1/4}
  \xkh{\mm{\xkh{\dz{|\wi{\vh}|^4}}^2}}^{1/4}.\label{fl:vbi2}
\end{flalign}By virtue of Minkowski's inequality, Ladyzhenskaya's inequality and Poincaré's inequality, it follows that
\begin{flalign}
  &\xkh{\mm{\xkh{\dz{|\wi{\mh}|^4}}^2}}^{1/4}
  \leq C\xkh{\dz{\xkh{\mm{|\wi{\mh}|^8}}^{1/2}}}^{1/2}\nonumber\\
  &\qquad=C\xkh{\dz{\norm{|\wi{\mh}|^2}^2_{4,G}}}^{1/2}
  \leq C\xkh{\dz{\norm{|\wi{\mh}|^2}_{2,G}\norm{\nh|\wi{\mh}|^2}_{2,G}}}^{1/2}\nonumber\\
  &\qquad\leq C\norm{\wi{\mh}}_4\xkh{\oo{|\wi{\mh}|^2|\nh\wi{\mh}|^2}}^{1/4}.\label{fl:vbi3}
\end{flalign}Applying \rf{fl:vbi3} to \rf{fl:vbi2} and using Young's inequality yield
\begin{flalign}
  &\mm{|\nh\ov{\vh}|\xkh{\dz{\xkh{|\wi{\vh}|^4+|\wi{\mh}|^4}}}^{1/2}\xkh{\dz{|\wi{\vh}|^4}}^{1/2}}\nonumber\\
  &\quad\leq C\norm{\nh\ov{\vh}}_{2,G}\norm{\wi{\mh}}_4\xkh{\oo{|\wi{\mh}|^2|\nh\wi{\mh}|^2}}^{1/4}
  \norm{\wi{\vh}}_4\xkh{\oo{|\wi{\vh}|^2|\nh\wi{\vh}|^2}}^{1/4}\nonumber\\
  &\quad\quad+C\norm{\nh\ov{\vh}}_{2,G}\norm{\wi{\vh}}^2_4\xkh{\oo{|\wi{\vh}|^2|\nh\wi{\vh}|^2}}^{1/2}\nonumber\\
  &\quad\leq C\norm{\nh\ov{\vh}}^2_{2,G}\xkh{\norm{\wi{\vh}}^4_4+\norm{\wi{\mh}}^4_4}
  +\frac{1}{8}\oo{\xkh{|\wi{\vh}|^2|\nh\wi{\vh}|^2+|\wi{\mh}|^2|\nh\wi{\mh}|^2}}.\label{fl:vbi4}
\end{flalign}By an argument similar to that for \rf{fl:vbi4}, we get 
\begin{flalign}
  &\mm{|\nh\ov{\mh}|\xkh{\dz{\xkh{|\wi{\vh}|^4
  +|\wi{\mh}|^4}}}^{1/2}\xkh{\dz{|\wi{\mh}|^4}}^{1/2}}\nonumber\\
  &\qquad\leq C\norm{\nh\ov{\mh}}^2_{2,G}\norm{\wi{\vh}}^4_4
  +C\norm{\nh\ov{\mh}}^2_{2,G}\norm{\wi{\mh}}^4_4\nonumber\\
  &\qquad\quad+\frac{1}{8}\oo{|\wi{\vh}|^2|\nh\wi{\vh}|^2}
  +\frac{1}{8}\oo{|\wi{\mh}|^2|\nh\wi{\mh}|^2}.\label{fl:vbi5}
\end{flalign}Substituting \rf{fl:vbi4} and \rf{fl:vbi5} into \rf{fl:vbi1} gives
\begin{flalign*}
  I_1&\leq C\xkh{\norm{\nh\ov{\vh}}^2_{2,G}+\norm{\nh\ov{\mh}}^2_{2,G}}
  \xkh{\norm{\wi{\vh}}^4_4+\norm{\wi{\mh}}^4_4}\nonumber\\
  &\quad+\frac{1}{4}\oo{|\wi{\vh}|^2|\nh\wi{\vh}|^2}+\frac{1}{4}\oo{|\wi{\mh}|^2|\nh\wi{\mh}|^2}.
\end{flalign*}From integration by parts we conclude that
\begin{flalign}
  I_2&=\oo{\dkh{\frac{1}{l}\dz{\zkh{(\wi{\mh}\d\nh)\wi{\vh}
  +(\nh\d\wi{\mh})\wi{\vh}}}}\d|\wi{\vh}|^2\wi{\vh}}\nonumber\\
  &=-\oo{\xkh{\frac{1}{l}\dz{(\wi{\mh}\otimes\wi{\vh})}}\d\nh(|\wi{\vh}|^2\wi{\vh})}\nonumber\\
  &\leq C\mm{\xkh{\dz{|\wi{\mh}||\wi{\vh}|}}\xkh{\dz{|\nh\wi{\vh}||\wi{\vh}|^2}}}\nonumber\\
  &\leq C\mm{\xkh{\dz{|\wi{\mh}|^2}}\xkh{\dz{|\nh\wi{\vh}||\wi{\vh}|^2}}}\nonumber\\
  &\quad+C\mm{\xkh{\dz{|\wi{\vh}|^2}}\xkh{\dz{|\nh\wi{\vh}||\wi{\vh}|^2}}}=:I_{21}+I_{22}.\label{fl:hbi1}
\end{flalign}For the integral term $I_{21}$ on the right-hand side of \rf{fl:hbi1}, we apply the Minkowski inequality and Gagliardo-Nirenberg inequality to obtain
\begin{flalign*}
  I_{21}&=C\mm{\xkh{\dz{|\wi{\mh}|^2}}\xkh{\dz{|\nh\wi{\vh}||\wi{\vh}|^2}}}\nonumber\\
  &\leq C\norm{|\wi{\vh}||\nh\wi{\vh}|}_2\xkh{\mm{\xkh{\dz{|\wi{\vh}|^2}}^3}}^{1/6}
  \xkh{\mm{\xkh{\dz{|\wi{\mh}|^2}}^3}}^{1/3}\nonumber\\
  &\leq C\norm{\nh\wi{\vh}}^{1/3}_2\norm{\wi{\vh}}^{2/3}_4\norm{\nh\wi{\mh}}^{2/3}_2
  \norm{\wi{\mh}}^{4/3}_4\norm{|\wi{\vh}||\nh\wi{\vh}|}_2.
\end{flalign*}Similarly, the integral term $I_{22}$ on the right-hand side of \rf{fl:hbi1} can be bounded as
\begin{flalign*}
  I_{22}&=C\mm{\xkh{\dz{|\wi{\vh}|^2}}\xkh{\dz{|\nh\wi{\vh}||\wi{\vh}|^2}}}\nonumber\\
  &\leq C\xkh{\mm{\xkh{\dz{|\wi{\vh}|^2}}^3}}^{1/2}
  \xkh{\oo{|\wi{\vh}|^2|\nh\wi{\vh}|^2}}^{1/2}\nonumber\\
  &\leq C\norm{\nh\wi{\vh}}_2\norm{\wi{\vh}}^2_4\xkh{\oo{|\wi{\vh}|^2|\nh\wi{\vh}|^2}}^{1/2}.
\end{flalign*}Due to the estimates for $I_{21}$ and $I_{22}$, we from Young's inequality deduce that
\begin{equation*}
  I_2\leq C\norm{\nh\wi{\vh}}^2_2\norm{\wi{\vh}}^4_4+C\norm{\nh\wi{\mh}}^2_2\norm{\wi{\mh}}^4_4
  +\frac{3}{16}\oo{|\wi{\vh}|^2|\nh\wi{\vh}|^2}.
\end{equation*}A similar argument as that of $I_2$ gives
\begin{flalign*}
  I_3&=\oo{\dkh{\frac{1}{l}\dz{\zkh{(\wi{\vh}\d\nh)\wi{\mh}
  +(\nh\d\wi{\vh})\wi{\mh}}}}\d|\wi{\mh}|^2\wi{\mh}}\nonumber\\
  &=-\oo{\xkh{\frac{1}{l}\dz{(\wi{\vh}\otimes\wi{\mh})}}\d\nh(|\wi{\mh}|^2\wi{\mh})}\nonumber\\
  &\leq C\norm{\nh\wi{\mh}}^2_2\norm{\wi{\mh}}^4_4+C\norm{\nh\wi{\vh}}^2_2\norm{\wi{\vh}}^4_4
  +\frac{5}{32}\oo{|\wi{\mh}|^2|\nh\wi{\mh}|^2}.
\end{flalign*}Thanks to Hölder's inequality, Minkowski's inequality and Ladyzhenskaya's inequality, we from Young's inequality get that
\begin{flalign*}
  I_4&=\oo{\zkh{\frac{1}{l}\dz{\xkh{\dx{\nh\ta}}}-\dx{\nh\ta}}\d
  \xkh{|\wi{\vh}|^2\wi{\vh}+|\wi{\mh}|^2\wi{\mh}}}\nonumber\\
  &\leq C\mm{\xkh{\dz{|\ta|}}\zkh{\dz{\xkh{|\nh\wi{\vh}||\wi{\vh}|^2+|\nh\wi{\mh}||\wi{\mh}|^2}}}}\nonumber\\
  &\leq C\norm{|\wi{\vh}||\nh\wi{\vh}|}_2\xkh{\norm{\ta}_2+\norm{\nh\ta}_2}
  \xkh{\dz{\xkh{\mm{|\wi{\vh}|^4}}^{1/2}}}^{1/2}\nonumber\\
  &\quad+C\norm{|\wi{\mh}||\nh\wi{\mh}|}_2\xkh{\norm{\ta}_2+\norm{\nh\ta}_2}
  \xkh{\dz{\xkh{\mm{|\wi{\mh}|^4}}^{1/2}}}^{1/2}\nonumber\\
  &\leq C\xkh{\norm{\ta}^2_2+\norm{\nh\ta}^2_2}+C\xkh{\norm{\ta}^2_2+\norm{\nh\ta}^2_2}
  \xkh{\norm{\wi{\vh}}^4_4+\norm{\wi{\mh}}^4_4}\nonumber\\
  &\quad+\frac{1}{16}\oo{|\wi{\vh}|^2|\nh\wi{\vh}|^2}+\frac{3}{16}\oo{|\wi{\mh}|^2|\nh\wi{\mh}|^2},
\end{flalign*}where the integration by parts is uesd. Combining the estimates for $I_1$, $I_2$, $I_3$ and $I_4$, we have
\begin{flalign*}
  &\frac{d}{dt}\xkh{\norm{\wi{\vh}}^4_4+\norm{\wi{\mh}}^4_4}
  +\oo{\xkh{|\wi{\vh}|^2|\n\wi{\vh}|^2+|\wi{\mh}|^2|\n\wi{\mh}|^2}}\nonumber\\
  &\qquad\leq C\xkh{\norm{(\nh\vh,\nh\mh)}^2_2+\norm{(\ta,\nh\ta)}^2_2}
  \xkh{\norm{\wi{\vh}}^4_4+\norm{\wi{\mh}}^4_4}+C\norm{(\ta,\nh\ta)}^2_2,  
\end{flalign*}which yields the estimate in Proposition \ref{po:r2} by Gronwall's inequality and Proposition \ref{po:r1}.
\end{proof}

Furthermore, we need to derive the $L^4$ estimate on the temperature $\ta$ in order to obtain the $L^2$ estimate on $(\pz\vh,\pz\mh,\pz\ta)$.
\begin{proposition}\label{po:r3}
Assume that $\ta^{in} \in H^1(\O)$. Then we have
\begin{equation*}
  \sup_{0 \leq s \leq t}\norm{\ta}^4_4(s)+\ds{\oo{|\ta|^2|\n\ta|^2}} \leq r_3
\end{equation*}for any $t \in [0,\infty)$, where $r_3=C\norm{\ta^{in}}^4_{H^1(\O)}.$
\end{proposition}
\begin{proof}
Taking the dot product of equation \rf{fl:tae} with $|\ta|^2\ta$ and integrating over $\O$, it follows from integration by parts that
\begin{equation}
  \frac{1}{4}\frac{d}{dt}\norm{\ta}^4_4+\oo{\xkh{|\ta|^2|\n\ta|^2+2|\ta|^2\abs{\n|\ta|}^2}}
  +\sigma\norm{\ta}^4_{4,\Gamma_s}=0,\label{eq:ta4}
\end{equation}where we have used the following fact that
\begin{equation*}
  \oo{\zkh{(\vh+\mh)\d\nh\ta-\xkh{\dx{\nh\d(\vh+\mh)}}\pz\ta}|\ta|^2\ta}=0.
\end{equation*}Integrating equation \rf{eq:ta4} in time between $0$ to $t$, we get
\begin{equation*}
  \norm{\ta}^4_4+\ds{\oo{|\ta|^2|\n\ta|^2}} \leq \norm{\ta^{in}}^4_4.
\end{equation*}Applying the Sobolev embedding theorem to the above inequality gives the estimate in the Proposition \ref{po:r3}. 
\end{proof}

According to Propositions \ref{po:r1}--\ref{po:r3}, we can carry out the $L^2$ estimate on $(\pz\vh,\pz\mh,\pz\ta)$.
\begin{proposition}\label{po:r4}
Assume that $(\vh^{in},\mh^{in},\ta^{in}) \in H^1(\O)$. Then we have
\begin{equation*}
  \sup_{0 \leq s \leq t}\norm{(\pz\vh,\pz\mh,\pz\ta)}^2_2(s)
  +\ds{\norm{\n(\pz\vh,\pz\mh,\pz\ta)}^2_2} \leq r_4(t)
\end{equation*}for any $t \in [0,\infty)$, where
\begin{equation*}
r_4(t)=C(1+t)e^{C(1+t)\zkh{1+r^2_1(t)+r_2(t)+r^2_2(t)+r_3+r^2_3}}
\zkh{\norm{(\pz\vh^{in},\pz\mh^{in},\pz\ta^{in})}^2_2+r_1(t)}.
\end{equation*}
\end{proposition}
\begin{proof}
Multiplying \rf{fl:uhe}, \rf{fl:bhe} and \rf{fl:tae} by $-\pzz\vh$, $-\pzz\mh$ and $-\pzz\ta$, respectively, and integrating over $\O$, we use integration by parts to obtain
\begin{flalign}
  &\frac{1}{2}\frac{d}{dt}\norm{(\pz\vh,\pz\mh,\pz\ta)}^2_2+\norm{\n(\pz\vh,\pz\mh,\pz\ta)}^2_2
  +\sigma\norm{\pz\ta}^2_{2,\Gamma_s}\nonumber\\
  &\qquad=\frac{1}{2}\oo{\zkh{(\vh+\mh)\d\nh\ta-\xkh{\dx{\nh\d(\vh+\mh)}}\p_z\ta}\pzz\ta}\nonumber\\
  &\qquad\quad+\oo{\zkh{(\vh\d\nh)\mh-\xkh{\dx{\nh\d\vh}}\p_z\mh}\d\pzz\mh}\nonumber\\
  &\qquad\quad+\oo{\zkh{(\mh\d\nh)\vh-\xkh{\dx{\nh\d\mh}}\p_z\vh}\d\pzz\vh}\nonumber\\
  &\qquad\quad+\oo{\xkh{\dx{\nh\ta}}\d\pzz\vh}+\oo{\xkh{\dx{\nh\ta}}\d\pzz\mh}\nonumber\\
  &\qquad=:I_1+I_2+I_3+I_4+I_5.
\end{flalign}Due to integration by parts and Hölder's inequality, we have
\begin{flalign}
  I_1&=\oo{\zkh{(\vh+\mh)\d\nh\ta-\xkh{\dx{\nh\d(\vh+\mh)}}\p_z\ta}\pzz\ta}\nonumber\\
  &=\oo{\zkh{\xkh{\nh\d\pz\vh}\ta\pz\ta+\xkh{\pz\vh\d\nh\pz\ta}\ta-2\xkh{\vh\d\nh\pz\ta}\pz\ta}}\nonumber\\
  &\quad+\oo{\zkh{\xkh{\nh\d\pz\mh}\ta\pz\ta+\xkh{\pz\mh\d\nh\pz\ta}\ta-2\xkh{\mh\d\nh\pz\ta}\pz\ta}}\nonumber\\
  &\leq C\norm{\ta}_4\norm{\pz\ta}_4\xkh{\norm{\nh\pz\vh}_2+\norm{\nh\pz\mh}_2}
  +C\xkh{\norm{\pz\vh}_4+\norm{\pz\mh}_4}\norm{\ta}_4\norm{\nh\pz\ta}_2\nonumber\\
  &\quad+C\xkh{\norm{\wi{\vh}}_4+\norm{\wi{\mh}}_4}\norm{\pz\ta}_4\norm{\nh\pz\ta}_2
  +C\oo{\xkh{|\ov{\vh}|+|\ov{\mh}|}|\pz\ta||\nh\pz\ta|}.\label{fl:rh1}
\end{flalign}By virtue of Lemma \ref{le:f123} and Poincaré's inequality, we from Young's inequality deduce that
\begin{flalign*}
  &\oo{\xkh{|\ov{\vh}|+|\ov{\mh}|}|\pz\ta||\nh\pz\ta|}\\
  &\qquad\leq C\norm{\vh}^{1/2}_2\norm{\nh\vh}^{1/2}_2\xkh{\norm{\pz\ta}_2
  +\norm{\pz\ta}^{1/2}_2\norm{\nh\pz\ta}^{1/2}_2}\norm{\nh\pz\ta}_2\\
  &\qquad\quad+C\norm{\mh}^{1/2}_2\norm{\nh\mh}^{1/2}_2\xkh{\norm{\pz\ta}_2
  +\norm{\pz\ta}^{1/2}_2\norm{\nh\pz\ta}^{1/2}_2}\norm{\nh\pz\ta}_2\\
  &\qquad\leq C\xkh{1+\norm{\vh}^2_2\norm{\nh\vh}^2_2
  +\norm{\mh}^2_2\norm{\nh\mh}^2_2}\norm{\pz\ta}^2_2+\frac{1}{22}\norm{\nh\pz\ta}^2_2.
\end{flalign*}Substituting the above inequality into \rf{fl:rh1}, it follows from the Lebesgue interpolation inequality and Young's inequality that
\begin{flalign*}
  I_1&\leq C\xkh{1+\norm{\ta}^4_4+\norm{\ta}^8_4}\norm{(\pz\vh,\pz\mh)}^2_2
  +\frac{1}{15}\norm{\n(\pz\vh,\pz\mh,\pz\ta)}^2_2\\
  &\quad+C\xkh{\norm{\ta}^4_4+\norm{\ta}^8_4+\norm{\wi{\vh}}^4_4+\norm{\wi{\vh}}^8_4
  +\norm{\wi{\mh}}^4_4+\norm{\wi{\mh}}^8_4}\norm{\pz\ta}^2_2\\
  &\quad+C\xkh{1+\norm{\vh}^2_2\norm{\nh\vh}^2_2+\norm{\mh}^2_2\norm{\nh\mh}^2_2}\norm{\pz\ta}^2_2.
\end{flalign*}By an argument similar to that for the term $I_1$, the terms $I_2$ and $I_3$ can be bounded as 
\begin{flalign*}
  I_2&=\oo{\zkh{(\vh\d\nh)\mh-\xkh{\dx{\nh\d\vh}}\p_z\mh}\d\pzz\mh}\\
  &=\oo{\zkh{\xkh{\nh\d\pz\vh}\mh\d\pz\mh+\xkh{\pz\vh\d\nh}\pz\mh\d\mh-2\xkh{\vh\d\nh}\pz\mh\d\pz\mh}}\\
  &\leq C\oo{\xkh{|\mh||\pz\vh|+|\vh||\pz\mh|}|\nh\pz\mh|}+C\oo{|\mh||\pz\mh||\nh\pz\vh|}\\
  &\leq C\xkh{1+\norm{\wi{\vh}}^4_4+\norm{\wi{\vh}}^8_4
  +\norm{\wi{\mh}}^4_4+\norm{\wi{\mh}}^8_4}\norm{(\pz\vh,\pz\mh)}^2_2\\
  &\quad+C\xkh{\norm{\vh}^2_2\norm{\nh\vh}^2_2+\norm{\mh}^2_2\norm{\nh\mh}^2_2}\norm{(\pz\vh,\pz\mh)}^2_2
  +\frac{1}{24}\norm{\n(\pz\vh,\pz\mh)}^2_2.
\end{flalign*}and
\begin{flalign*}
  I_3&=\oo{\zkh{(\mh\d\nh)\vh-\xkh{\dx{\nh\d\mh}}\p_z\vh}\d\pzz\vh}\\
  &\leq C\xkh{\norm{\wi{\vh}}_4\norm{\pz\mh}_4+\norm{\wi{\mh}}_4\norm{\pz\vh}_4}\norm{\nh\pz\vh}_2
  +C\norm{\wi{\vh}}_4\norm{\pz\vh}_4\norm{\nh\pz\mh}_2\\
  &\quad+C\oo{\xkh{|\ov{\vh}||\pz\mh|+|\ov{\mh}||\pz\vh|}|\nh\pz\vh|}+C\oo{|\ov{\vh}||\pz\vh||\nh\pz\mh|}\\
  &\leq C\xkh{\norm{\wi{\mh}}^4_4+\norm{\wi{\mh}}^8_4+\norm{\mh}^2_2\norm{\nh\mh}^2_2}
  \norm{(\pz\vh,\pz\mh)}^2_2+\frac{2}{17}\norm{\n(\pz\vh,\pz\mh)}^2_2\\
  &\quad+C\xkh{1+\norm{\wi{\vh}}^4_4+\norm{\wi{\vh}}^8_4
  +\norm{\vh}^2_2\norm{\nh\vh}^2_2}\norm{(\pz\vh,\pz\mh)}^2_2,
\end{flalign*}respectively. Using integration by parts, Hölder's inequality and Young's inequality, we get
\begin{flalign*}
  I_4+I_5&=\oo{\xkh{\dx{\nh\ta}}\d\pzz\vh}+\oo{\xkh{\dx{\nh\ta}}\d\pzz\mh}\\
  &=\oo{\ta(\nh\d\pz\vh+\nh\d\pz\mh)}\\
  &\leq C\norm{\ta}^2_2+\frac{2}{45}\norm{\nh\pz\vh}^2_2+\frac{3}{45}\norm{\nh\pz\mh}^2_2.
\end{flalign*}Combining the estimates for $I_1$, $I_2$, $I_3$, $I_4$ and $I_5$ gives
\begin{flalign*}
  &\frac{d}{dt}\norm{(\pz\vh,\pz\mh,\pz\ta)}^2_2+\norm{\n(\pz\vh,\pz\mh,\pz\ta)}^2_2\\
  &\quad\leq C\xkh{1+\norm{\ta}^8_4+\norm{\wi{\mh}}^4_4+\norm{\wi{\mh}}^8_4
  +\norm{\mh}^2_2\norm{\nh\mh}^2_2}\norm{(\pz\vh,\pz\mh,\pz\ta)}^2_2\\
  &\quad\quad+C\xkh{\norm{\ta}^4_4+\norm{\wi{\vh}}^4_4+\norm{\wi{\vh}}^8_4
  +\norm{\vh}^2_2\norm{\nh\vh}^2_2}\norm{(\pz\vh,\pz\mh,\pz\ta)}^2_2+C\norm{\ta}^2_2.
\end{flalign*}Owing to Propositions \ref{po:r1}--\ref{po:r3}, the estimate in Proposition \ref{po:r4} follows, by applying Gronwall's inequality to the above inequality.
\end{proof}

With the aid of Proposition \ref{po:r1} and Proposition \ref{po:r4}, we will perform the $L^2$ estimate on $(\n\vh,\n\mh,\n\ta)$.
\begin{proposition}\label{po:r5}
Assume that $(\vh^{in},\mh^{in},\ta^{in}) \in H^1(\O)$. Then we have
\begin{equation*}
  \sup_{0 \leq s \leq t}\norm{\n(\vh,\mh,\ta)}^2_2(s)
  +\ds{\xkh{\norm{\la(\vh,\mh,\ta)}^2_2+\norm{\pt(\vh,\mh,\ta)}^2_2}} \leq r_5(t)
\end{equation*}for any $t \in [0,\infty)$, where
\begin{equation*}
r_5(t)=Ce^{C(1+t)\zkh{1+r^2_1(t)+r^2_4(t)+r_1(t)r_4(t)}}
\zkh{\norm{\n(\vh^{in},\mh^{in},\ta^{in})}^2_2+\norm{\ta^{in}}^2_2+r_1(t)}.
\end{equation*}
\end{proposition}
\begin{proof}
Taking the $L^2$ inner product of equations \rf{fl:uhe}, \rf{fl:bhe} and \rf{fl:tae} with $\pt\vh-\la\vh$, $\pt\mh-\la\mh$ and $\pt\ta-\la\ta$, respectively, and integrating by parts, we have
\begin{flalign}
  &\frac{d}{dt}\xkh{\norm{\n(\vh,\mh,\ta)}^2_2+\sigma\norm{\ta}^2_{2,\Gamma_s}}
  +\norm{\la(\vh,\mh,\ta)}^2_2+\norm{\pt(\vh,\mh,\ta)}^2_2\nonumber\\
  &\qquad=\oo{\zkh{(\mh\d\nh)\vh-\xkh{\dx{\nh\d\mh}}\p_z\vh}\d\xkh{\la\vh-\pt\vh}}\nonumber\\
  &\qquad\quad+\oo{\zkh{(\vh\d\nh)\mh-\xkh{\dx{\nh\d\vh}}\p_z\mh}\d\xkh{\la\mh-\pt\mh}}\nonumber\\
  &\qquad\quad+\frac{1}{2}\oo{\zkh{(\vh+\mh)\d\nh\ta
  -\xkh{\dx{\nh\d(\vh+\mh)}}\p_z\ta}\xkh{\la\ta-\pt\ta}}\nonumber\\
  &\qquad\quad+\oo{\xkh{\dx{\nh\ta}}\d\zkh{\xkh{\la\vh-\pt\vh}+\xkh{\la\mh-\pt\mh}}}.\label{fl:nvm}
\end{flalign}Owing to Lemma \ref{le:f123} and Poincaré's inequality, it follows from Young's inequality that
\begin{flalign}
  &\oo{\zkh{(\mh\d\nh)\vh-\xkh{\dx{\nh\d\mh}}\p_z\vh}\d\xkh{\la\vh-\pt\vh}}\nonumber\\
  &\qquad\leq C\mm{\xkh{\dz{(|\mh|+|\pz\mh|)}}\xkh{\dz{|\nh\vh||\pt\vh-\la\vh|}}}\nonumber\\
  &\qquad\quad+C\mm{\xkh{\dz{|\nh\mh|}}\xkh{\dz{|\pz\vh||\pt\vh-\la\vh|}}}\nonumber\\
  &\qquad\leq C\xkh{1+\norm{\pz\mh}^2_2+\norm{\mh}^2_2\norm{\n\mh}^2_2+\norm{\pz\mh}^2_2\norm{\n\pz\mh}^2_2}\norm{\n\vh}^2_2\nonumber\\
  &\qquad\quad+C\xkh{1+\norm{\pz\vh}^2_2+\norm{\pz\vh}^4_2+\norm{\pz\vh}^2_2\norm{\n\pz\vh}^2_2}\norm{\n\mh}^2_2\nonumber\\
  &\qquad\quad+C\norm{\pz\mh}^4_2\norm{\n\vh}^2_2+\frac{1}{12}\xkh{\norm{\pt\vh}^2_2+\norm{\la\vh}^2_2+\norm{\la\mh}^2_2}.\label{fl:nvm1}
\end{flalign}By a similar argument as that of the first term on the right-hand side of \rf{fl:nvm}, we get
\begin{flalign}
  &\oo{\zkh{(\vh\d\nh)\mh-\xkh{\dx{\nh\d\vh}}\p_z\mh}\d\xkh{\la\mh-\pt\mh}}\nonumber\\
  &\qquad\leq C\xkh{\norm{\vh}^2_2\norm{\nh\vh}^2_2+\norm{\pz\vh}^2_2\norm{\n\vh}^2_2+\norm{\pz\vh}^2_2\norm{\nh\pz\vh}^2_2}\norm{\n\mh}^2_2\nonumber\\
  &\qquad\quad+C\xkh{\norm{\pz\mh}^2_2\norm{\n\mh}^2_2+\norm{\pz\mh}^2_2\norm{\nh\pz\mh}^2_2+\norm{\n\mh}^2_2}\norm{\n\vh}^2_2\nonumber\\
  &\qquad\quad+C\norm{\n\vh}^2_2+C\norm{\n\mh}^2_2+\frac{3}{32}\xkh{\norm{\pt\mh}^2_2+\norm{\la\mh}^2_2+\norm{\la\vh}^2_2}\label{fl:nvm2}
\end{flalign}and
\begin{flalign}
  &\oo{\zkh{(\vh+\mh)\d\nh\ta
  -\xkh{\dx{\nh\d(\vh+\mh)}}\p_z\ta}\xkh{\la\ta-\pt\ta}}\nonumber\\
  &\qquad\leq C\xkh{\norm{\pz\vh}^2_2+\norm{\vh}^2_2\norm{\n\vh}^2_2+\norm{\pz\vh}^4_2+\norm{\pz\vh}^2_2\norm{\n\pz\vh}^2_2}\norm{\n\ta}^2_2\nonumber\\
  &\qquad\quad+C\xkh{\norm{\mh}^2_2\norm{\n\mh}^2_2+\norm{\pz\mh}^2_2+\norm{\pz\mh}^2_2\norm{\n\pz\mh}^2_2+\norm{\pz\mh}^4_2}\norm{\n\ta}^2_2\nonumber\\
  &\qquad\quad+C\xkh{1+\norm{\pz\ta}^2_2+\norm{\pz\ta}^2_2\norm{\n\pz\ta}^2_2+\norm{\pz\ta}^4_2}\norm{(\n\vh,\n\mh)}^2_2\nonumber\\
  &\qquad\quad+C\norm{\n\ta}^2_2+\frac{1}{10}\xkh{\norm{\la\vh}^2_2+\norm{\la\mh}^2_2+\norm{\la\ta}^2_2+\norm{\pt\ta}^2_2}.\label{fl:nvm3}
\end{flalign}For the last term on the right-hand side of \rf{fl:nvm}, we use Hölder's inequality and Young's inequality to obtain
\begin{flalign}
  &\oo{\xkh{\dx{\nh\ta}}\d\zkh{\xkh{\la\vh-\pt\vh}+\xkh{\la\mh-\pt\mh}}}\nonumber\\
  &\qquad\leq \mm{\xkh{\dz{|\nh\ta|}}\xkh{\dz{(|\pt\vh-\la\vh|+|\pt\mh-\la\mh|)}}}\nonumber\\
  &\qquad\leq C\norm{\n\ta}^2_2+\frac{1}{28}\xkh{\norm{\pt\vh}^2_2+\norm{\la\vh}^2_2+\norm{\pt\mh}^2_2+\norm{\la\mh}^2_2}.\label{fl:nvm4}
\end{flalign}Substituting \rf{fl:nvm1}--\rf{fl:nvm4} into \rf{fl:nvm} gives
\begin{flalign*}
  &\frac{d}{dt}\xkh{2\norm{(\n\vh,\n\mh,\n\ta)}^2_2+2\sigma\norm{\ta}^2_{2,\Gamma_s}}
  +\norm{(\la\vh,\la\mh,\la\ta)}^2_2+\norm{(\pt\vh,\pt\mh,\pt\ta)}^2_2\\
  &\qquad\leq C\xkh{\norm{\pz\vh}^2_2+\norm{\vh}^2_2\norm{\n\vh}^2_2+\norm{\pz\vh}^2_2\norm{\n\vh}^2_2
  +\norm{\pz\vh}^2_2\norm{\n\pz\vh}^2_2}\norm{\n(\mh,\ta)}^2_2\\
  &\qquad\quad+C\xkh{\norm{\mh}^2_2\norm{\n\mh}^2_2+\norm{\n\mh}^2_2
  +\norm{\pz\mh}^2_2\norm{\n\pz\mh}^2_2+\norm{\pz\mh}^4_2}\norm{\n(\vh,\ta)}^2_2\\
  &\qquad\quad+C\xkh{1+\norm{\pz\ta}^2_2+\norm{\pz\ta}^2_2\norm{\n\pz\ta}^2_2
  +\norm{\pz\ta}^4_2}\norm{\n(\vh,\mh)}^2_2+C\norm{\n\ta}^2_2.
\end{flalign*}By virtue of Proposition \ref{po:r1} and Proposition \ref{po:r4}, the estimate in Proposition \ref{po:r5} is obtained by applying Gronwall's inequality to the above inequality.
\end{proof}

\section{Proof of Theorem 1.1}\label{se:4}
Based on the energy estimates in Proposition \ref{po:r1} and Proposition \ref{po:r5}, we now give the proof of Theorem~\ref{th:ubt}.

\begin{proof}[Proof of Theorem~\ref{th:ubt}]
Let $r(t)=r_1(t)+r_5(t)$. Then $r(t)$ is a nonnegative continuously increasing function defined on $[0,\infty)$. According to Proposition \ref{po:r1} and Proposition \ref{po:r5}, we have
\begin{equation*}
  \sup_{0 \leq s \leq t}\norm{(\vh,\mh,\ta)}^2_{H^1}(s)
  +\ds{\xkh{\norm{\n(\vh,\mh,\ta)}^2_{H^1}+\norm{\pt(\vh,\mh,\ta)}^2_2}} \leq r(t).
\end{equation*}For any $T>0$, it can be deduced from the above estimate that
\begin{equation}\label{eq:ubts}
  \sup_{0 \leq t \leq T}\norm{(\uh,\bh,\ta)}^2_{H^1}(t)
  +\int^T_0{\xkh{\norm{\n(\uh,\bh,\ta)}^2_{H^1}+\norm{\pt(\uh,\bh,\ta)}^2_2}}dt \leq Cr(T).
\end{equation}As a consequence, the strong solution $(\uh,\bh,\ta)$ exists globally in time, with the regularity
\begin{gather*}
  (\uh,\bh,\ta) \in C([0,T];H^1(\O)) \cap L^2(0,T;H^2(\O)),\\
  (\pt\uh,\pt\bh,\pt\ta) \in L^2(0,T;L^2(\O)).
\end{gather*}\indent 
Next, we show the continuous dependence on the initial data and the uniqueness of strong solutions.~Denote by $(\uf,\bf,\tf)$ and $(\ug,\bg,\tg)$ the strong solutions of system \rf{fl:uhr}--\rf{fl:tar} with corresponding pressures $\pf$ and $\pg$, and initial data $(\uc,\bc,\tc)$ and $(\ud,\bd,\td)$, respectively. Let
\begin{equation*}
  (\Uh,\Bh,\Th,\Pn)=(\uf-\ug,\bf-\bg,\tf-\tg,\pf-\pg).
\end{equation*}Then $(\Uh,\Bh,\Th)$ satisfies the following system:
\begin{flalign}
  &\pt\Uh-\la\Uh+(\uf\d\nh)\Uh-\xkh{\dx{\nh\d\uf}}\pz\Uh+\nh\Pn\nonumber\\
  &+\xkh{\dx{\nh\d\Bh}}\pz\bg+(\Uh\d\nh)\ug-\xkh{\dx{\nh\d\Uh}}\pz\ug\nonumber\\
  &-(\bf\d\nh)\Bh+\xkh{\dx{\nh\d\bf}}\pz\Bh-(\Bh\d\nh)\bg+\dx{\nh\Th}=0, \label{fl:uhrz}\\
  &\pt\Bh-\la\Bh+(\uf\d\nh)\Bh-\xkh{\dx{\nh\d\uf}}\pz\Bh\nonumber\\
  &+\xkh{\dx{\nh\d\Bh}}\pz\ug+(\Uh\d\nh)\bg-\xkh{\dx{\nh\d\Uh}}\pz\bg\nonumber\\
  &-(\bf\d\nh)\Uh+\xkh{\dx{\nh\d\bf}}\pz\Uh-(\Bh\d\nh)\ug=0, \label{fl:bhrz}\\
  &\pt\Th-\la\Th+\uf\d\nh\Th-\xkh{\dx{\nh\d\uf}}\pz\Th+\Uh\d\nh\tg\nonumber\\
  &-\xkh{\dx{\nh\d\Uh}}\pz\tg=0, \label{fl:tarz} 
\end{flalign}subject to the initial and boundary conditions
\begin{gather}
  (\Uh,\Bh,\Th)|_{t=0}=(\Uh^{in},\Bh^{in},\Th^{in}), \label{eq:ubtrz}\\
  (\pz\Uh,\pz\Bh,\pz\Th)|_{{\Gamma_u}\cup{\Gamma_b}}=0, \label{ga:maurz}\\
  (\Uh,\Bh)|_{\Gamma_s}=0, (\p_n \Th+\sigma\Th)|_{\Gamma_s}=0. \label{ga:masrz}
\end{gather}Multiplying equations \rf{fl:uhrz}, \rf{fl:bhrz} and \rf{fl:tarz} by $\Uh$, $\Bh$ and $\Th$, respectively, and integrating over $\O$, then it follows from integration by parts that
\begin{flalign}
  &\frac{1}{2}\frac{d}{dt}\norm{(\Uh,\Bh,\Th)}^2_2+\norm{\n(\Uh,\Bh,\Th)}^2_2
  +\sigma\norm{\Th}^2_{2,\Gamma_s}\nonumber\\
  &\qquad=\oo{\xkh{\dx{\nh\d\Uh}}\xkh{\pz\ug\d\Uh+\pz\bg\d\Bh+\pz\tg\d\Th}}\nonumber\\
  &\qquad\quad+\oo{\xkh{-\dx{\nh\d\Bh}}\xkh{\pz\bg\d\Uh+\pz\ug\d\Bh}}\nonumber\\
  &\qquad\quad+\oo{\xkh{-\dx{\nh\d\bf}}\xkh{\pz\Uh\d\Bh+\pz\Bh\d\Uh}}\nonumber\\
  &\qquad\quad+\oo{\zkh{-\xkh{\Uh\d\nh\tg}\Th-\xkh{\dx{\nh\Th}}\d\Uh}}\nonumber\\
  &\qquad\quad+\oo{\zkh{(\bf\d\nh)\Bh-(\Uh\d\nh)\ug+(\Bh\d\nh)\bg}\d\Uh}\nonumber\\
  &\qquad\quad+\oo{\zkh{(\Bh\d\nh)\ug+(\bf\d\nh)\Uh-(\Uh\d\nh)\bg}\d\Bh}\label{fl:UBta}
\end{flalign}By virtue of Lemma \ref{le:f123}, Poincaré's inequality and Young's inequality, we get
\begin{flalign}
  &\oo{\xkh{\dx{\nh\d\Uh}}\xkh{\pz\ug\d\Uh+\pz\bg\d\Bh+\pz\tg\d\Th}}\nonumber\\
  &\qquad\quad+\oo{\xkh{-\dx{\nh\d\Bh}}\xkh{\pz\bg\d\Uh+\pz\ug\d\Bh}}\nonumber\\
  &\qquad\quad+\oo{\xkh{-\dx{\nh\d\bf}}\xkh{\pz\Uh\d\Bh+\pz\Bh\d\Uh}}\nonumber\\
  &\qquad\leq C\xkh{\norm{\pz\tg}^4_2+\norm{\pz\tg}^2_2\norm{\nh\pz\tg}^2_2}\norm{\Th}^2_2
  +\frac{3}{16}\xkh{\norm{\n\Uh}^2_2+\norm{\n\Bh}^2_2+\norm{\n\Th}^2_2}\nonumber\\
  &\qquad\quad +C\xkh{\norm{\pz\ug}^4_2+\norm{\pz\ug}^2_2\norm{\nh\pz\ug}^2_2
  +\norm{\nh\bf}^2_2\norm{\nh\nh\bf}^2_2}\xkh{\norm{\Uh}^2_2+\norm{\Bh}^2_2}\nonumber\\
  &\qquad\quad+C\xkh{\norm{\nh\bf}^4_2+\norm{\pz\bg}^2_2\norm{\nh\pz\bg}^2_2+\norm{\pz\bg}^4_2}
  \xkh{\norm{\Uh}^2_2+\norm{\Bh}^2_2}.\label{fl:UBtb}
\end{flalign}Using Hölder's inequality, the Lebesgue interpolation inequality and Poincaré's inequality, it can be deduced from Young's inequality that
\begin{flalign}
  &\oo{\zkh{-\xkh{\Uh\d\nh\tg}\Th-\xkh{\dx{\nh\Th}}\d\Uh}}\nonumber\\
  &\qquad\quad+\oo{\zkh{(\bf\d\nh)\Bh-(\Uh\d\nh)\ug+(\Bh\d\nh)\bg}\d\Uh}\nonumber\\
  &\qquad\quad+\oo{\zkh{(\Bh\d\nh)\ug+(\bf\d\nh)\Uh-(\Uh\d\nh)\bg}\d\Bh}\nonumber\\
  &\qquad\leq C\xkh{1+\norm{\nh\tg}^4_2+\norm{\n\bf}^4_2+\norm{\nh\ug}^4_2+\norm{\nh\bg}^4_2}
  \xkh{\norm{\Uh}^2_2+\norm{\Bh}^2_2+\norm{\Th}^2_2}\nonumber\\
  &\qquad\quad+\frac{3}{32}\xkh{\norm{\n\Uh}^2_2+\norm{\n\Bh}^2_2+\norm{\n\Th}^2_2}.\label{fl:UBtc}
\end{flalign}Substituting \rf{fl:UBtb} and \rf{fl:UBtc} into \rf{fl:UBta}, then we apply Gronwall's inequality to obtain
\begin{flalign*}
  &\norm{(\Uh,\Bh,\Th)}^2_2(t)+\ds{\norm{\n(\Uh,\Bh,\Th)}^2_2}
  \leq \exp\bigg\{C\ds{\norm{\pz\tg}^2_2\norm{\nh\pz\tg}^2_2}\nonumber\\
  &\qquad+C\ds{\xkh{1+\norm{\n\ug}^4_2+\norm{\pz\ug}^2_2\norm{\nh\pz\ug}^2_2
  +\norm{\nh\bf}^2_2\norm{\nh\nh\bf}^2_2+\norm{\n\tg}^4_2}}\nonumber\\
  &\qquad+C\ds{\xkh{\norm{\n\bf}^4_2+\norm{\pz\bg}^2_2\norm{\nh\pz\bg}^2_2
  +\norm{\n\bg}^4_2}}\bigg\}\norm{(\Uh^{in},\Bh^{in},\Th^{in})}^2_2.
\end{flalign*}owing to \rf{eq:ubts}, we have
\begin{equation*}
  \norm{(\Uh,\Bh,\Th)}^2_2(t)+\ds{\norm{\n(\Uh,\Bh,\Th)}^2_2}\leq e^{C\zkh{t+r^2(t)}}\norm{(\Uh^{in},\Bh^{in},\Th^{in})}^2_2,
\end{equation*}for any $t\in[0,\infty]$. The continuous dependence on the initial data and the uniqueness of
strong solutions are obtained from the above inequality.
\end{proof}

\paragraph{Acknowledgements.\MC\MC\MC}\small
\addcontentsline{toc}{section}{Acknowledgements}
This work was supported in part by the Guangxi Natural Science Foundation (No.2026GXNSFBA00640350, No.2024GXNSFBA010357), the Youth Project of Xiamen Natural Science Foundation (No.3502Z202472025), the National Natural Science Foundation of China (No.12501320), Center for Applied
Mathematics of Guangxi (Guangxi Normal University), and the Key Laboratory of Mathematical
Model and Application (Guangxi Normal University), Education Department of Guangxi Zhuang
Autonomous Region.



\paragraph{}

\end{document}